\documentclass[11pt,reqno]{amsart}
\usepackage{latexsym,amsmath}
\usepackage{amsfonts}
\usepackage{amssymb}
\usepackage{fixmath}

\usepackage{fullpage}
\usepackage{graphicx}
\usepackage[colorlinks=true,citecolor=blue]{hyperref}
\usepackage[dvipsnames]{xcolor}

\usepackage{enumerate}

\usepackage[T1]{fontenc}
\usepackage{fourier}
\usepackage{bbm}

\usepackage[boxed, linesnumbered, noend, noline]{algorithm2e}
\SetKwInput{KwData}{Input}
\SetKwInput{KwResult}{Output}

\usepackage{thmtools}
\hypersetup{colorlinks=true,linkcolor=blue}\usepackage[capitalise,nameinlink]{cleveref}

\numberwithin{equation}{section}

\newcommand\ra{\to}

\renewcommand{\epsilon}{\eps}
\renewcommand{\subset}{\subseteq}

\newtheorem{definition}{Definition}[section]
\newtheorem{claim}[definition]{Claim}

\newtheorem{remark}[definition]{Remark}
\newtheorem{theorem}[definition]{Theorem}
\newtheorem{lemma}[definition]{Lemma}
\newtheorem{proposition}[definition]{Proposition}
\newtheorem{corollary}[definition]{Corollary}

\newtheorem{question}[definition]{Question}

\newcommand\cA{\mathcal{A}}

\newcommand\cC{\mathcal{C}}

\newcommand\cE{\mathcal{E}}
\newcommand\cU{\mathcal{U}}

\newcommand\cQ{\mathcal{Q}}

\newcommand\cS{\mathcal{S}}
\newcommand\cT{\mathcal{T}}

\def\cE{{\mathcal E}}

\newcommand\eps{\varepsilon}

\newcommand\Erw{\mathbb{E}}
\newcommand{\vecone}{\mathbb{1}}

\newcommand{\Bin}{{\rm Bin}}

\newcommand\bc[1]{\left({#1}\right)}
\newcommand\cbc[1]{\left\{{#1}\right\}}

\def\?#1{}
\makeatletter
\def\whp{w.h.p\@ifnextchar-{.}{\@ifnextchar.{.\?}{\@ifnextchar,{.}{\@ifnextchar){.}{\@ifnextchar:{.:\?}{.\ }}}}}}
\makeatother

\makeatletter
\def\Whp{W.h.p\@ifnextchar-{.}{\@ifnextchar.{.\?}{\@ifnextchar,{.}{\@ifnextchar){.}{\@ifnextchar:{.:\?}{.\ }}}}}}
\makeatother

\newcommand\pr{\mathbb{P}}
\renewcommand\Pr{\pr}

\newcommand\Lem{Lemma}
\newcommand\Prop{Proposition}

\newcommand\Sec{Section}

\DeclareMathOperator{\hit}{hit}

\newcommand{\floor}[1]{\left\lfloor#1\right\rfloor}

\def\pr{{\mathbb P}}

\title{Graph bootstrap percolation on the hypercube}

\author{Pavel Zakharov}
\address[Pavel Zakharov]{Faculty of Mathematics, Bielefeld University,
Universit\"atsstra\ss{}e 25, 33615 Bielefeld, Germany}
\email{zakharov@math.uni-bielefeld.de}

\author{Fengxing Zhu}
\address[Fengxing Zhu]{School of Economics, The University of Sheffield, Elmﬁeld Building, Northumberland Rd, Sheffield S10 2TU, United Kingdom}
\email{fzhu9@sheffield.ac.uk}

\author{Maksim Zhukovskii}
\address[Maksim Zhukovskii]{School of Computer Science,
The University of Sheffield, Regent Court, 211 Portobello,
Sheffield S1 4DP, United Kingdom}
\email{m.zhukovskii@sheffield.ac.uk}

\begin{document}

\begin{abstract}
Let $F$ be a fixed subgraph of a hypercube with minimum degree $\delta(F)$ at least $2$. We prove that the critical probability for a $p$-random subgraph of $Q_n$ to percolate in $Q_n$ under $F$-bootstrap percolation is $1/2+o(1)$. Moreover, we establish a hitting-time version of this result. In the random graph process on $Q_n$, with high probability, the first time at which the graph percolates coincides with the first time at which its minimum degree reaches $\delta(F)-1$.
\end{abstract}

\maketitle

\section{Introduction}



Bootstrap percolation is a class of discrete-time dynamical processes in which the evolution of a system is determined by local interactions among its elements. Bootstrap percolation was introduced by Chalupa, Leath and Reich \cite{CLR} in the study of diluted magnetic systems and has since found connections with various problems in statistical physics, including metastability \cite{AizenmanLebowitz}, zero-temperature Ising dynamics \cite{Morris2011}, and kinetically constrained models of glassy dynamics \cite{CancriniEtAl,TBF}. The model has also attracted considerable attention in probabilistic and extremal combinatorics~\cite{Alon1985,BBDCM2012,BBM2012,Bollobas-wsat,Holroyd2003,JLTV,Morris2009}. In its classical formulation, one considers a graph $G$ together with an initial set of active vertices. Given an integer $r\geq 1$, the process evolves by declaring a previously non-active vertex active whenever it has at least $r$ active neighbours.  

Independently, Bollob\'{a}s~\cite{Bollobas-wsat} introduced $F$-bootstrap percolation --- 
  an edge-based analogue of $r$-neighbour bootstrap percolation. In this model, the update rule is governed by a fixed graph $F$. In the process, an edge gets activated if it is the only missing active edge of some copy of $F$ in the ambient graph $G$. Formally, let $A_0\subset G$ be a spanning subgraph of $G$, whose edges are treated as initially active. In each step $t\geq 1$, a graph $A_t=A_{t-1}\cup E_t$ contains all previously activated edges $e\in A_{t-1}$ and all edges $e\in E_t$ such that $F_e\setminus e\subset A_{t-1}$ for some copy $F_e\subset G$ of $F$ containing $e$. As soon as the process stabilises, we denote the final graph $A_t$ by $\langle A_0\rangle_F$.

In both versions of the process, since infection is irreversible, the set of active cells grows and eventually reaches a stable configuration, when $G$ is finite. Of particular interest is the question of whether the infection ultimately occupies the entire set of cells (either vertices or edges of $G$). In his foundational paper~\cite{Bollobas-wsat}, Bollob\'as initiated the study of the associated {\it extremal} problem, which asks for the minimum number of initially active edges $|A_0|$ required for the process to activate every edge of $G$. This quantity $\mathrm{wsat}(G,F)$, known as the {\it weak $F$-saturation number} of $G$, has since been investigated extensively~\cite{Alon1985,BBMR,Bidgoli,Frankl1982,Kalai1984,KS,KMM2021,Lovasz1977,MNS2017,TZ-JCTB,TZ-combi}.

Motivated in part by applications in statistical physics, a complementary line of research concerns the \emph{average-case} behaviour of bootstrap percolation,
where initially active elements are chosen independently, with probability $p$. This probabilistic version of the classical $r$-neighbour bootstrap percolation process has been extensively investigated on various families of graphs. Much of the early work focused on finite grids, where the principal challenge was to determine the critical probability required for the infection to spread throughout the entire graph. Following the seminal work of Aizenman and Lebowitz~\cite{AizenmanLebowitz}, a major breakthrough was achieved by Holroyd~\cite{Holroyd2003}, who determined the sharp asymptotic threshold for the $2$-neighbour process on the two-dimensional grid $[n]^2$. This result was subsequently extended by Balogh, Bollob\'{a}s, Duminil-Copin and Morris~\cite{BBDCM2012}, who determined the asymptotic critical probability for all fixed integers $d\geq r\geq2$ on the $d$-dimensional grid $[n]^d$. 

Of particular interest is bootstrap percolation on the $n$-dimensional hypercube $Q_n$, where the dimension tends to infinity. For the $2$-neighbour process, Balogh and Bollob\'{a}s~\cite{BB2006} determined the critical probability up to constant factors. Their result was subsequently refined by Balogh, Bollob\'{a}s and Morris~\cite{BBM2010}, who obtained the asymptotic of the critical probability. In contrast, the problem of determining the critical probability for any fixed infection threshold $r\geq 3$ remained open until a recent result~\cite{resolution} that confirms the conjecture of Balogh, Bollob\'{a}s, and Morris~\cite{BBM2010}. The regime in which the infection threshold grows with the dimension has also been investigated, including majority bootstrap percolation and polynomially growing thresholds~\cite{BBM2009Majority,CollaresErdeGeislerKang2026,Zhu2026}.

In an $F$-bootstrap process, one starts with a random subgraph $G_p$ of the ambient graph $G$ (known as {\it bond percolation}), obtained by including each edge independently with probability $p$. The critical probability is defined as
\[
p_c(G,F):=\inf\left\{p\in[0,1]:
\mathbb{P}\big(\langle G_p\rangle_F=G\big)\geq\frac12\right\}.
\]
Balogh, Bollob\'{a}s and Morris~\cite{BBM2012} initiated the systematic study of the process on the complete graph $K_n$, with the initially active edges forming an Erd\H{o}s--R\'{e}nyi random graph $G_{n,p}$. They investigated the critical probability $p_c(K_n,F)$ for several choices of the graph $F$, obtaining, in particular, bounds for $F=K_r$. The case $r=3$ is equivalent to the classical connectivity problem for $G_{n,p}$, while for $r=4$ they showed that $p_c(K_n,K_4)=\Theta((n\log n)^{-1/2})$. The latter result was subsequently sharpened by Kolesnik~\cite{Kolesnik2022}, who established $p_c(K_n,K_4)\sim(3n\log n)^{-1/2}$.
Further progress was made by Bartha and Kolesnik~\cite{BarthaKolesnik2024}, who obtained bounds for more general graphs $F$. More recently, Bartha, Kolesnik, Kronenberg and Peled~\cite{BKKP2025} determined the sharp asymptotic threshold for $K_r$-percolation for every fixed $r\geq5$. Finally, Kolesnik, Makai, Nenadov, P\'{e}rez-Gim\'{e}nez, Pra{\l}at and the last author of this paper~\cite{KMNP-GPZ} established the asymptotic order of $p_c(K_n,F)$ up to polylogarithmic factors for every fixed graph $F$, resolving a general problem posed by Balogh, Bollob\'{a}s and Morris.


In this paper, we resolve the average-case problem for edge-based
bootstrap percolation on the hypercube for \emph{all graphs $F$
of minimum degree at least two}. More precisely, we prove that
$p_c(Q_n,F)=1/2+o(1)$ as $n\to\infty$ for every fixed subgraph
$F$ of a hypercube with $\delta(F)\geq 2$. Moreover, we show
that whp\footnote{With high probability, that is with probability approaching 1 as $n\to\infty$.} the hitting time for complete
activation coincides with the hitting time for the minimum degree
of $(Q_n)_p$ to reach $\delta(F)-1$.

Since removing isolated vertices from $F$ does not affect
$p_c(Q_n,F)$ for large $n$, the only case left unresolved by our main result
is that of graphs $F$ with $\delta(F)=1$. This case exhibits
fundamentally different behaviour. In particular, when
$F\cong K_{1,\ell}$, $\ell\geq 2$, is a star, we have
$p_c(Q_n,F)=2^{-n^{\Theta(1)}}$
(see~\cref{sc:stars} for details). Actually, a simple coupling argument shows that $\log p_c(Q_n,K_{1,\ell+1})$ differ by a constant factor from the logarithm of the critical probability for the $\ell$-neighbour process, implying asymptotic (up to a constant factor) of $\log p_c(Q_n,K_{1,\ell})$ for all fixed $\ell$, due to the recent result for the vertex process~\cite{resolution}.


We also note that the edge-version of the process on the hypercube $Q_d$ was studied extensively in the context of weak saturation. In particular,  $\mathrm{wsat}(Q_d,F)$ is known for hypercubes $F\cong Q_{\ell}$~\cite{JohnsonPinto2017,MNS2017}, for even cycles $F\cong C_{2\ell}$~\cite{JohnsonPinto2017,MNS2017}, and for stars $F\cong K_{1,\ell}$~\cite{MorrisonNoel2018,HambardzumyanHatamiQian2020,MiralaeiMohammadianTayfehRezaie2026,MorrisonOgden2024}.

\subsection{Percolated hypercube}

The $n$-dimensional binary hypercube $Q_n$
is the graph with vertex set $V_n:=\{0, 1\}^n$ where an edge connects
two vertices if and only if they differ in a single coordinate. We consider bond percolation on the $n$-dimensional binary hypercube $Q_n$. In this model, every edge of $Q_n$ is retained independently with probability $p$; we denote the corresponding distribution by $\cQ_{n,p}$.

Consider the random graph process $\cQ(t)$, $t=0,1,\ldots,|Q_n|$, where $\cQ(0)$ is an empty graph on $V_n$ and, at every step $t$, a missing edge $\{u_t,v_t\}\in Q_n\setminus \cQ(t-1)$ is sampled uniformly at random and added to the random graph: $\cQ(t)=\cQ(t-1)\cup\{u_t,v_t\}$.

Let us recall that a graph property is {\it increasing} if it is closed under the addition of edges, that is whenever $H$ is a spanning subgraph of $G$ and $H$ has the property, then $G$ has this property as well. For an increasing graph property $\mathcal{F}$, let $\tau_{\mathcal{F}}$ be its hitting time, that is the first time $t$ such that $\cQ(t)\in\mathcal{F}$. Since $\mathcal{F}$ is increasing, we have that $\cQ(t)\in\mathcal{F}$ if and only if $t\geq\tau_{\mathcal{F}}$.

Let $\mathcal{F}_{\ell}$ be the increasing property that the minimum degree is at least $\ell$ and let $\tau_{\ell}:=\tau_{\mathcal{F}_{\ell}}$ be its hitting time. A graph is {\it $\ell$-connected} if it has more than $\ell$ vertices and remains connected after the deletion of any of its $\ell-1$ vertices. In particular, an $\ell$-connected graph has minimum degree at least $\ell$. In the random graph process the latter two properties 
 appear simultaneously whp at $t\approx|Q_n|/2$, as the following classical result asserts.

\begin{theorem}
[\cite{BKL,BOLLOBAS_1990,DFF,Weber}]
\label{thm:Bol}
For every integer $\ell\geq 1$, whp $\tau_{\ell}$ equals the hitting time for $\ell$-connectivity. Moreover, for every real $c$, setting $p=\frac{1}{2}+\frac{(\ell-1)\log n+c}{2n}$, and $\mathbf{Q}\sim\mathcal{Q}_{n,p}$,
$$
 \mathbb{P}(\mathbf{Q}\text{ has minimum degree at least }\ell)=\mathbb{P}(\mathbf{Q}\text{ is }\ell\text{-connected})+o(1)=\exp(-e^{-c}/(\ell-1)!)+o(1).
$$
\end{theorem}

Our paper proves that, for $F$ of minimum degree $\ell+1$, the property that the random graph $F$-percolates in $Q_n$ has exactly the same hitting time whp --- see the next section. In our proofs, we will make use of the corollary of~\cref{thm:Bol} stated below.

The standard argument for asymptotic equivalence of probabilities of monotone properties in the uniform model $\mathcal{Q}(t)$ and the binomial model $\mathcal{Q}_{n,p}$ implies that, for every fixed $\ell\geq 1$, whp $\tau_{\ell}=0.49|Q_n|+\omega\left(\sqrt{|Q_n}|\right)$.
Since the number of edges in $\mathcal{Q}_{n,0.49}$ is $0.49|Q_n|+O_{\Pr}\left(\sqrt{|Q_n}|\right)$, we get the following useful corollary that asserts that whp $\mathcal{Q}_{n,0.49}$ requires additional edges to be sampled in order to hit $\mathcal{F}_{\ell}$. 
\begin{corollary}
\label{cor:hit}
For every integer $\ell\geq 1$, there exists a coupling $(\mathbf{Q},\mathbf{Q}^{\hit})$, where $\mathbf{Q}\sim\mathcal{Q}_{n,0.49}$  and $\mathbf{Q}^{\hit}\sim \mathcal{Q}(\tau_{\ell})$ such that $\mathbf{Q} \subseteq \mathbf{Q}^{\hit}$ whp.
\end{corollary}

\subsection{Main result: graphs with minimum degree at least 2}

Let $F$ be a subgraph of $Q_n$ of constant size and minimum degree $\ell\geq 2$.
 Consider an $F$-process that starts from an initially active spanning subgraph $Q\subset Q_n$. If $Q$ has at least one vertex with degree at most $\ell-2$, then none of the edges in $Q_n\setminus Q$ incident to this vertex gets activated in the process. In other words, the property $\langle Q\rangle=Q_n$ implies $Q\in\mathcal{F}_{\ell-1}$. Our main result asserts that these two properties happen in the random graph process simultaneously whp.

\begin{theorem}\label{thm:main}
    Let $\ell'\geq\ell\geq 2$ be fixed integers. Let $\mathbf{Q}^{\hit} \sim\mathcal{Q}(\tau_{\ell - 1})$.
    Then for any $F \subseteq Q_{\ell'}$ such that $F$ has minimum degree $\ell$, whp $\langle\mathbf{Q}^{\hit}\rangle_{F}=Q_n$. 
\end{theorem}

In particular, $p_c(Q_n,F)=\frac{1}{2}+o(1)$. From~\cref{thm:Bol} and~\cref{thm:main}, we also get that, for $p=\frac{1}{2}+\frac{(\ell-1)\log n+c}{2n}$ and $\mathbf{Q}\sim\mathcal{Q}_{n,p}$,
$$
 \mathbb{P}(\langle\mathbf{Q}\rangle_{F}=Q_n)=\exp(-e^{-c}/(\ell-1)!)+o(1).
$$

\subsection{Proof strategy} 

The proof consists of two main steps. Let $\mathbf{Q}^{\mathrm{hit}}\supseteq \mathbf{Q}\sim\mathcal{Q}_{n,0.49}$ whp. Let $\mathbf{L}$ be the set of all vertices that have degrees at most $0.1n$ in $\mathbf{Q}$.

\begin{enumerate}

\item We show that whp every edge of $Q_n$ that is not incident to a vertex in $\mathbf{L}$ becomes active (\cref{lem:main_hit}).

\item We show that whp the set $\mathbf{L}$ is ``scattered'' in the sense that any two distinct vertices in $\mathbf{L}$ are sufficiently far apart. Consequently, for every remaining inactive edge $e$ incident to a vertex $v\in\mathbf{L}$, the following two properties hold:
\begin{itemize}
\item $v$ has degree at least $\ell-1$ in $\mathbf{Q}^{\mathrm{hit}}$;
\item $e$ is contained in a copy of $Q_{\ell'}$ in which $v$ is the only vertex belonging to $\mathbf{L}$. In particular, by~\cref{lem:main_hit}, all edges of this copy that are not incident to $v$ are already active.
\end{itemize}
Together, these properties allow us to activate all remaining edges.
\end{enumerate}

The main idea behind the proof of~\cref{lem:main_hit} is to propagate activation from a small, initially active subcube by extending it one dimension at a time. To illustrate this idea, observe that whp there exists a subcube $Q'$ of dimension $\Omega(\log\log\log n)$, say, that is entirely contained in $\mathbf{Q}$ and is therefore initially active. However, a difficulty arises already at the first extension step. Indeed, the subgraph of $\mathbf{Q}$ induced by the parallel subcube $Q'':=Q'\oplus e_i$ may contain vertices of small degree, possibly even isolated vertices, preventing us from activating all edges incident to them. Nevertheless, we show that, with high probability, every edge of $Q''$ that is not incident to a vertex in the set $\mathbf{L}(Q'')$ of low-degree vertices becomes active (\cref{prop:combined}). This argument can then be applied recursively as we extend the subcube along successive coordinate directions.

One difficulty with this approach is that the set of exceptional vertices accumulates throughout the recursion and eventually becomes larger than the original set $\mathbf{L}$. Indeed, a vertex of small degree within a low-dimensional subcube may have large degree in the ambient hypercube. We overcome this difficulty by showing that, at a later stage of the process, the accumulated set of exceptional vertices can be reduced to $\mathbf{L}$ (\cref{prop:scattered_X} and \cref{prop:reduce_to_L_delta}).

A more subtle difficulty lies in obtaining probability estimates that are sufficiently strong to accommodate a union bound over both the possible choices of the initially active subcube and the successive steps of the recursion. Overcoming this difficulty is the main technical challenge of the proof and constitutes the content of \cref{lem:phase_1} and \cref{lem:phase_2}. To this end, we divide the activation process into four phases. Let $\varepsilon,\varepsilon'>0$ be suitably small constants.

\noindent{\it Phase 0.} We find an initially active $\log\log\log n$-subcube \(Q^{(0)}\) by exploring at most \(n^{1/3}\cdot\log\log\log n\) coordinate directions. Exploring this many directions allows us to obtain a sufficiently strong bound on the probability of failure.

\noindent{\it Phase 1.} We expose \(n^{1/3+\varepsilon}\) previously unexplored coordinate directions and find an \(n^\varepsilon\)-dimensional extension \(Q^{(1)}\) of \(Q^{(0)}\) in which every edge that is not incident to an exceptional vertex becomes active. As in Phase 0, the number of available coordinate directions allows us to obtain the required probability estimate.

\noindent{\it Phase 2.} We expose all remaining coordinate directions and extend the active subcube successively along these directions. We show that, for all but $n^{\varepsilon'}$ extension steps, all edges that are not incident to exceptional vertices become active. Again, we establish a sufficiently strong bound on the probability of failure.

\noindent{\it Phase 3.} Finally, we revisit the coordinate directions along which the extension attempts in Phases 0–2 were unsuccessful. By \cref{lem:phase_2}, provided that the number of such directions is sufficiently small, we can complete the activation process, thereby establishing \cref{lem:main_hit}.


\section{Notation and terminology} 

\subsection{General notation}   For a positive integer $n$, let $[n]:=\{1,\ldots,n\}$.
We write $Q_n$ for the $n$-dimensional hypercube, with
vertex set
\[
V_n:=V(Q_n)=\{0,1\}^n,
\]
and write $\mathrm{dim}Q_n=n$.
For a graph $G$ and a set $U\subseteq V(G)$, we denote
by $G[U]$ the subgraph of $G$ induced by $U$.
We occasionally identify a graph with its edge set
when no confusion arises.

We identify $V_n$ with the vector space $\mathbb{F}_2^n$ and denote by $e_1,\ldots,e_n$ the standard basis vectors, where $e_j$ has a $1$ in the $j$-th coordinate and $0$ elsewhere. For $u,v\in V_n$, we  write $u\oplus v$ for the coordinate-wise addition over $\mathbb{F}_2$.
For $U\subseteq V_n$ and $v\in V_n$, we define
\[
U\oplus v:=\{u\oplus v:u\in U\}.
\]
For a positive integer $r$ and $v\in V_n$, we denote by
\[
\mathcal{B}_r(v):=
\{u\in V_n:d(u,v)\leq r\}
\]
the ball of radius $r$ centred at $v$ in $Q_n$,
where $d=d_{Q_n}$ denotes the graph distance in $Q_n$, which is equivalent to the Hamming distance in $\mathbb F^n_2$.

Finally, we write $\operatorname{Bin}(n,p)$ for the
binomial distribution with parameters $n$ and $p$.
By a slight abuse of notation, we also use
$\operatorname{Bin}(n,p)$ to denote a random variable
with this distribution.

\subsection{Subcubes and scattered sets}

We naturally call an induced subgraph $Q'\subset Q_n$ a {\it subcube} of $Q_n$ if  there exist $I\subset [n]$ and constants $a_i\in\{0,1\}$ for $i\in I$ such that 
\begin{itemize}
\item every vertex $(x_1,\ldots,x_n)\in V(Q')$ has $x_i=a_i$ for $i\in I$,
\item for every tuple $a_j\in\{0,1\}$, $j\in[n]\setminus I$, there exists a vertex $(x_1,\ldots,x_n)\in V(Q')$ with all $x_i=a_i$, $i\in [n]$. 
\end{itemize}
Every $i\in I$ is called {\it a fixed direction} and every $i\in[n]\setminus I$ is called {\it a free direction.} We have $\mathrm{dim}(Q')=n-|I|$. 

For a subcube $Q' \subset Q_n$ with a fixed direction $j$, the subcube  $Q' \oplus e_j$ is obtained from $Q'$ by flipping the $j$th coordinate of each vertex. With some abuse of notation, we write $Q' \cup (Q' \oplus e_j):=Q_n[V(Q' \cup (Q' \oplus e_j))]$ for the induced subcube, consisting of $Q'$, $Q' \oplus e_j$, and the perfect matching between them. 

For positive integers $r$ and $d$, we say that a set $W \subseteq V_n$ is {\it $(r, d)$-scattered} if for any vertex $v \in V_n$, there are at most $d$ vertices from $W$ in the ball of radius $r$ around $v$ in $Q_n$, that is $|\mathcal{B}_r(v)\cap W|\leq d$. Sometimes we use the notion of scatteredness with respect to a subcube of $Q_n$.


\subsection{Activation processes}

Sample $\mathbf{Q}\sim\cQ_{n,p}$.
For a subcube $Q' \subseteq Q_n$ and a positive real $\delta$, denote by $\mathbf{L}_{\delta}(Q')$ the set of vertices of $Q'$ that have at most $\delta \cdot \dim(Q')$ incident edges in $Q'\cap \mathbf{Q}$ (that is, initially active edges in $Q'$).
Everywhere in the paper we set $\delta=0.1$. Therefore, we omit the corresponding index and write $\mathbf{L}(Q')$ for $\mathbf{L}_{0.1}(Q')$. When $Q'=Q_n$, we also write $\mathbf{L}=\mathbf{L}(Q_n)$.

Let $1\leq\ell\leq n$ be integers.  
 For a set $W\subset V_n$, consider the following {\it $W$-avoiding $Q_{\ell}$-process.} For a spanning subgraph $H \subseteq Q_n$ set $\cA_0^{(\ell)}(H^+;W^-) : = E(H)$.
 For $i \geq 1$,
\begin{multline*}
    \cA^{(\ell)}_{i}(H^+;W^-) := \cA^{(\ell)}_{i - 1}(H^+;W^-) \\
    \cup \cbc{ e \in E(Q_n)\mid  \exists S\subset Q_n: \, S\cong Q_{\ell}, \, e \in E(S),  \, V(S) \cap W = \emptyset,\, E(S) \backslash \cbc{e} \subseteq \cA^{(\ell)}_{i - 1}(H^+;W^-)} ,
\end{multline*}
that is the set of active edges $\cA^{(\ell)}_{i}(H^+;W^-)$ at time $i$ extends the set of previously activated edges by adding all edges that activate a copy of $Q_{\ell}$ that is disjoint with $W$. Also let
$$
\cA^{(\ell)}(H^+;W^-) := \bigcup_{i \geq 0} \cA^{(\ell)}_{i}(H^+;W^-)
$$
be the set of all edges activated in the $W$-avoiding process. For $H=\mathbf{Q}\sim\cQ_{n, p}$, we omit the $H^+$ and write $\cA^{(\ell)}_{i}(W^-)$ and $\cA^{(\ell)}(W^-)$, for the sake of brevity and clarity of notation.

\subsection{Concentration inequalities.} We will frequently use the following version of the Chernoff bound (see, e.g.,~\cite[Exercise 5]{AlonSpencer2016}). Let $\xi\sim\mathrm{Bin}(n,0.49)$. Then, for $\delta\in(0,0.49)$,
\begin{equation}
 \mathbb{P}(\xi\leq\delta n)\leq 2^{H(\delta)n}0.49^{\delta n} 0.51^{(1 - \delta)n},
\label{eq:Chernoff}
\end{equation}
where $H(\delta)=-\delta \log_2\delta-(1-\delta)\log_2(1-\delta)$. In particular, if $\delta=0.1$, we get $\mathbb{P}(\xi<\delta n)\leq 2^{-cn}$, where $c>0.508$.

Another result we are going to use is the lower tail from Janson's inequality \cite[Theorem 8.7.2]{AlonSpencer2016}.
For a finite set $\Gamma$, let $\Gamma_p$ be a random subset, such that every $i \in \Gamma$ is included in $\Gamma_p$ independently with probability $p_i\in[0,1]$.
For some family $S$ of subsets of $\Gamma$, set
\begin{align*}
    X = \sum_{A \in S} \vecone_{\{A\subset\Gamma_p\}}, \qquad \Delta = {1 \over 2} \sum_{A \neq B, A \cap B \neq \emptyset} \Erw\left[\vecone_{\{A\subset\Gamma_p\}}\cdot \vecone_{\{B\subset\Gamma_p\}}\right].
\end{align*}
Then for $0 \leq t \leq \Erw X$,
\begin{equation}
    \Pr\bc{ X \leq \Erw X - t } \leq \exp\bc{-{t^2 \over 2\Erw X + 4 \Delta}}.
\label{eq:Janson}
\end{equation}

Finally, we recall Harris's inequality.
\begin{theorem}[\cite{Harris}]
\label{th:Harris}
Let $\xi_1,\ldots,\xi_n\sim\mathrm{Bernoulli}(p)$ be independent, and let $f,g:\{0,1\}^n\to\{0,1\}$ be coordinatewise non-decreasing functions. Then $$
\mathbb{E}(f(\xi_1,\ldots,\xi_n)g(\xi_1,\ldots,\xi_n))\geq\mathbb{E}f(\xi_1,\ldots,\xi_n)\mathbb{E}g(\xi_1,\ldots,\xi_n).
$$
\end{theorem}

\section{Proof of~\cref{thm:main}}

In this section, we derive~\cref{thm:main} from our main technical contribution,~\cref{lem:main_hit}, which we state below. The rest of the paper is devoted to its proof.

\begin{theorem}\label{lem:main_hit}
    Let $p=p(n) \geq 0.49$, $\mathbf{Q}\sim\mathcal{Q}_{n,p}$.
    Then for any fixed integers $\ell' \geq \ell \geq 1$, $d\geq 1$, 
    and $(2\ell', d)$-scattered $W\subset V_n$, with probability $1 - \exp\left(-\Omega\left(n^{3^{-\ell}}\right)\right)$, 
    \begin{align*}
        Q_n[V_n \backslash (W \cup \mathbf{L})] \subseteq \cA^{(\ell)}(W^-).
    \end{align*}
\end{theorem}


\begin{proof}[Proof of~\cref{thm:main}]
    By~\cref{cor:hit}, there exists a coupling $(\mathbf{Q},\mathbf{Q}^{\hit})$ such that $\mathbf{Q}\sim\mathcal{Q}_{n,0.49}$ and whp $\mathbf{Q} \subseteq \mathbf{Q}^{\hit}$. Recall that $\mathbf{L}=\mathbf{L}(Q_n)$ is defined for the random graph $\mathbf{Q}$.
    \cref{lem:main_hit} asserts that whp
    \begin{align*}
        Q_n[V_n \backslash \mathbf{L}] \subseteq \cA^{(\ell')}(\varnothing^-) \subseteq \cA^{(\ell')}((\mathbf{Q}^{\hit})^+;\varnothing^-),
    \end{align*}
    that is whp all edges that do not touch the small degree vertices from $\mathbf{L}$ get activated.
    It remains to activate the remaining edges of $Q_n$ with at least one endpoint in $\mathbf{L}$.

   Let us first show that whp $\mathbf{L}$ is $(2\ell',1)$-scattered. Note that the scatteredness follows from the property that any two vertices in  $\mathbf{L}$ are at distance bigger than $4\ell$. Indeed, if for $w\in V_n$ there exist $u\neq v\in \mathbf{L}\cap\mathcal{B}_{2\ell}(w)$, then the distance between $u$ and $v$ is at most $4\ell$. Fix a vertex $v$. It has at most $n^{4\ell}$ vertices  in $\mathcal{B}_{4\ell}(v)$. Then, by the union bound, the probability that at least one of them belongs to $\mathbf{L}$ and that $v\in\mathbf{L}$ is at most $n^{4\ell'}\mathbb{P}(\mathrm{Bin}(n,0.49)\leq 0.1n)\cdot \mathbb{P}(\mathrm{Bin}(n-1,0.49)\leq 0.1n)$. By the union bound and the Chernoff bound~\eqref{eq:Chernoff}, the probability that $\mathbf{L}$ is not $(2\ell',1)$-scattered is at most
\begin{equation}
     2^n\cdot  n^{4\ell'}\mathbb{P}(\mathrm{Bin}(n,0.49)\leq 0.1n)\cdot\mathbb{P}(\mathrm{Bin}(n-1,0.49)\leq 0.1n)\leq n^{4\ell'}\cdot 2^{n-2\cdot 0.508n+O(1)}\leq 2^{-0.01n}=o(1),
     \label{eq:chernoff-scattered}
\end{equation}
for large enough $n$, completing the proof of whp scatteredness.

Now, we assume that the property that $\mathbf{L}$ is $(2\ell',1)$-scattered holds deterministically. Take any $v\in \mathbf{L}$ and any edge $\{v,u\}$ in $Q_n\setminus \mathbf{Q}^{\hit}$. Let $\mathcal{E}_v$ be a set of some $\ell-1$ edges of $\mathbf{Q}^{\hit}$ incident to $v$. Let $Q'\cong Q_{\ell'-1}$ be a subcube of $Q_n$ that contains $v$, contains all the edges from $\mathcal{E}_v$, but does not contain $u$. Let $j$ be the fixed direction of $Q'$ such that $u=v\oplus e_j$. Let $Q''=Q'\oplus e_j$. Since $\mathbf{L}$ is $(2\ell,1)$-scattered, we get that all vertices of $Q'\cup Q''$ except for $v$ do not belong to $\mathbf{L}$. Therefore all edges of $Q'\cup Q''$ that do not touch $v$ get activated in the $Q_{\ell'}$-process, and, since $F\subset Q_{\ell'}$, also in the $F$-process. The $\ell-1$ edges from $\mathcal{E}_v$ are initially active since they belong to $\mathbf{Q}^{\hit}$. Since $F$ has minimum degree $\ell$, the edge $\{u,v\}$ of $Q'\cup Q''$ gets activated in the $F$-process as well, due to edge-transitivity of $Q_{\ell'}$.
This completes the proof.
\end{proof}

\section{Proof of~\cref{lem:main_hit}}

First of all, we notice that the statement of \cref{lem:main_hit} is trivial in the case of $\ell=1$ since the $W$-avoiding $Q_1$-process activates every edge in $Q_n[V_n\setminus W]$. 

Throughout this section, $\ell\geq 2$ is a fixed integer. The statement of \cref{lem:main_hit} for the fixed $\ell$ follows from the two lemmas stated below. 
These lemmas split the activation of the hypercube into two parts. In particular, the first lemma corresponds to the first three phases of the activation process, and the second lemma corresponds to the last phase.


Let $\cS$ be the set of pairs of sets $S^+\subset\left[n^{1/3+10^{-\ell}}\right]$ and $S^-\subset[n]\setminus\left[n^{1/3+10^{-\ell}}\right]$ such that $|S^+|=n^{10^{-\ell}}$ and $|S^-|\leq n^{3^{-\ell}-30^{-\ell}}$. For $(S^+,S^-)\in\mathcal{S}$, denote by $Q^0_{S^+,S^-}$ a subcube of $Q_n$, containing $0^n$ with the set of free directions $S^+ \cup \left([n]\setminus\left(S^-\cup\left[n^{1/3+10^{-\ell}}\right]\right)\right)$. We have $|\cS|=\exp\left(o\left(n^{3^{-\ell}}\right)\right)$.

\begin{lemma}\label{lem:phase_1}
Let $p \geq 0.49$ and let $\mathbf{Q}\sim\mathcal{Q}_{n,p}$. Let $\ell' \geq \ell$ and $d\geq 1$ be fixed integers. For any $(2\ell', d)$-scattered set $W$,
    with probability $1 - \exp\left(-\Omega\left(n^{3^{-\ell}}\right)\right)$,
    there exists a pair of sets $(S^+,S^-)\in\cS$ such that
    \begin{equation}
        Q_n\biggl[V\left(Q_{S^+,S^-}^0\right) \backslash \left(W \cup \mathbf{L}\left(Q_{S^+,S^-}^0\right)\right)\biggr] \subseteq \cA^{(\ell)}\biggl(\left(\mathbf{Q}\left[V\left(Q^0_{S^+,S^-}\right)\right]\right)^+; \, W^-\biggr).
    \label{eq:S_0-active}
    \end{equation}
\end{lemma}

\cref{lem:phase_2} below ensures that if we start from any (almost) active subcube $Q^0_{S^+,S^-}$, it is  possible to activate (almost) everything in $Q_n$.
 For a $(2\ell', d)$-scattered set $W$ and a pair $(S^+,S^-)\in\cS$, let $\mathcal{B}(S^+,S^-)$ be the event that~\eqref{eq:S_0-active} holds, $\mathbf{L}(Q_{S^+,S^-}^0)$ is $(2\ell',1)$-scattered, and $\mathbf{L}(Q_{S^+,S^-}^0)$ has cardinality at most $1.415^{m}$.

\begin{lemma}\label{lem:phase_2}
    Let $p\geq 0.49$ and $\mathbf{Q}\sim\mathcal{Q}_{n,p}$. Fix $(S^+,S^-) \in \cS$. Let $\ell'\geq\ell$ and $d\geq 1$ be fixed integers. Let $W$ be a  $(2\ell', d)$-scattered set. Then
   $$ 
    \mathbb{P}\left(Q_n\biggl[V_n\setminus(W\cup\mathbf{L})\biggr] \subseteq \cA^{(\ell)}(W^-) 
    \,\mid\,\mathcal{B}(S^+,S^-)\right) = 1 - \exp\left(-\Omega\left(n^{3^{-\ell}}\right)\right).
    $$
\end{lemma}

We also need the following technical proposition in order to justify that $\mathbf{L}(Q^0_{S^+,S^-})$ is scattered and $|\mathbf{L}(Q^0_{S^+,S^-})|\leq 1.415^m$ with high enough probability.

\begin{proposition}\label{prop:scattered_X}
    Let $p\geq 0.49$ and $\mathbf{Q}\sim\mathcal{Q}_{n,p}$. Fix an integer $\ell'\geq 2.$ Let $Q'\subset Q_n$ be a subcube of dimension $m=m(n)=\omega(1)$ with a fixed direction $j\in[n]$. Set $Q'' := Q' \oplus e_j$. Also let $X\subset V(Q')$ be $(2\ell',1)$-scattered and $|X| \leq 1.415^m$.
    Then the set $X \cup \mathbf{L}(Q'')$ has size at most $|X|+0.415\cdot 1.415^{m}$, and is $(2\ell',1)$-scattered with probability $1 - e^{-\Omega(m)}$.
\end{proposition}
\begin{proof}
    The scatteredness of $X$ implies the property that any two vertices in  $X$ are at distance bigger than $4\ell'$. Indeed, if there are two vertices $v,u\in X$ at distance at most $4\ell'$ from each other, take a shortest path from $v$ to $u$ in $Q_n$, and fix its central vertex $w$ (any of the two, if the length is odd). Then, both $u$ and $v$ belong to the $(2\ell')$-ball around $w$ --- a contradiction with the scatteredness. The opposite implication is also true: if $w\in V_n$ has $u\neq v\in X$ in its $(2\ell')$-neighbourhood, then the distance between $u$ and $v$ is at most $4\ell'$.

    For convenience, we let $X'=X$ and $X''=X'\oplus e_j$. Note that $X''$ is $(2\ell',1)$-scattered as well.
    We need to show that the probability that there are two vertices in $X'' \cup \mathbf{L}(Q'')$ at distance at most $4\ell'$ is small.

     Take $v \in X''$. Then any vertex $u\neq v$ from $X''\cup\mathbf{L}(Q'')$ in the $(4\ell')$-ball around $v$  belongs to $\mathbf{L}(Q'')$. 
    Consequently, by~\eqref{eq:Chernoff},
        \begin{align*}
            \Pr\bc{\text{there is $u \in \mathbf{L}(Q'')\cap\mathcal{B}_{4\ell'}(v)$}}
            &\leq
            m^{4\ell'} \cdot \Pr\bc{\Bin(m, p) \leq \delta m}
            \\
            &\leq
            m^{4\ell'} \cdot \Pr\bc{\Bin(m, 0.49) \leq 0.1 m}
            \\
            &\leq 2^{- 0.508m},
        \end{align*}
        for large enough $m$.
        By the union bound, there are no such vertices $v\in X''$ with probability at least 
        $$
        1 - 2^{- 0.508 m} \cdot 1.415^m = 1 - e^{-\Omega(m)}.
        $$
        On the other hand, by~\eqref{eq:Chernoff},
        \begin{align*}
            \Pr\bc{\text{there are $v\neq u$ in $\mathbf{L}(Q'')$ at distance at most $4\ell'$}}
             \leq 2^m \cdot m^{4\ell'} \cdot \Pr\bc{\Bin(m,p) \leq \delta m}^2
            \leq 2^{-0.01 m},
        \end{align*}
        for large enough $m$. The union bound completes the proof that $X'' \cup \mathbf{L}(Q'')$ is $(2\ell',1)$-scattered with probability $1-e^{-\Omega(m)}$.

    It remains to show that $|\mathbf{L}(Q'') \cup X''| \leq 1.415^{m + 1}$ with the same probability bound. Since $|X''|\leq 1.415^m$, we need to estimate the probability of the event $|\mathbf{L}(Q'')|\leq 0.415\cdot 1.415^m$.
    By~\eqref{eq:Chernoff}, we have
    \begin{align*}
        \Erw |\mathbf{L}(Q'')|=2^{m}\cdot \mathbb{P}(\mathrm{Bin}(m,p)\leq\delta m)\leq 2^{m-0.508 m}=2^{0.492m},
    \end{align*}
    for large $m$. By Markov's inequality, $|\mathbf{L}(Q'')| \leq 2^{0.498m}<0.415 \cdot 1.415^m$ with probability at least $1 - 2^{-0.001m}$, completing the proof.
\end{proof}

\begin{proof}[Proof of~\cref{lem:main_hit}]
    For $\ell = 1$ the statement is straightforward.
    Henceforth, let $\ell \geq 2$. Due to~\cref{lem:phase_1}, we get that, with probability, $1-\exp\left(-\Omega\left(n^{3^{-\ell}}\right)\right)$, there exists $(S^+,S^-)\in\cS$ such that~\eqref{eq:S_0-active} holds. Moreover, since $|\cS| = \exp\left(o\left(n\right)\right)$, due to~\cref{prop:scattered_X} applied with $X=\varnothing$, with probability $1-\exp\left(-\Omega\left(n^{3^{-\ell}}\right)\right)$,
    there exists $(S^+,S^-)\in\cS$ such that $\mathcal{B}(S^+,S^-)$ holds.

 Let $(S^+,S^-)=\mathbf{S}$ be a uniformly random pair of sets satisfying $\mathcal{B}(S^+,S^-)$. If there is no such pair, then $\mathbf{S}$ is uniformly random over the entire $\mathcal{S}$. Then,
    \begin{align*}
 \mathbb{P}\left(Q_n\biggl[V_n\setminus(W\cup\mathbf{L})\biggr] \not\subseteq \cA^{(\ell)}(W^-) \right) & =\sum_{S\in\cS}
 \mathbb{P}\left(Q_n\biggl[V_n\setminus(W\cup\mathbf{L})\biggr] \not\subseteq \cA^{(\ell)}(W^-), \,
    \mathbf{S}=(S^+,S^-)\right)\\
    &\leq
    \sum_{S\in\cS}
 \mathbb{P}\left(Q_n\biggl[V_n\setminus(W\cup\mathbf{L})\biggr] \not\subseteq \cA^{(\ell)}(W^-), \,
    \mathcal{B}(S^+,S^-)\right)+\exp\left(-\Omega\left(n^{3^{-\ell}}\right)\right)\\
    &\leq
    \sum_{S\in\cS}
 \mathbb{P}\left(Q_n\biggl[V_n\setminus(W\cup\mathbf{L})\biggr] \not\subseteq \cA^{(\ell)}(W^-) \,\mid \,
    \mathcal{B}(S^+,S^-)\right)\exp\left(-\Omega\left(n^{3^{-\ell}}\right)\right)\\
    &=\exp\left(-\Omega\left(n^{3^{-\ell}}\right)\right)\cdot|\cS|+\exp\left(-\Omega\left(n^{3^{-\ell}}\right)\right)\\
    &=\exp\left(-\Omega\left(n^{3^{-\ell}}\right)\right),
\end{align*}    
  due to~\cref{lem:phase_2} and since $|\cS| = \exp\left(o\left(n^{3^{-\ell}}\right)\right)$. This completes the proof.
\end{proof}

\section{Proofs of~\cref{lem:phase_1}~and~\cref{lem:phase_2}}

Recall $\ell\geq 2$ is fixed. We need three auxiliary propositions that we state and prove in~\cref{sc:propositions}. Lemmas are proved in~\cref{sc:lm1-proof}~and~\cref{sc:lm2-proof}. 

\subsection{Propositions: transitions between dimensions}
\label{sc:propositions}

Propositions in this section ensure that, during the percolation process, we can add a dimension to an already active subcube with high enough probability.

\begin{proposition}\label{prop:reduce_to_L_delta}
    Let $\ell' \geq \ell$ and $d_1,d_2\geq 1$ be fixed integers and let $X$ be a $(2\ell',d_1)$-scattered set and $W$ be a $(2\ell',d_2)$-scattered set. Let $H\subset Q_n$ be a spanning subgraph that activate in the $W$-avoiding $Q_{\ell}$-process all edges that do not touch the set $X\cup W$, that is 
    $$
    Q_n[V_n\setminus(X\cup W)]\subset\cA^{(\ell)}(H^+; \, W^-).
    $$
    Let $L\subset V_n$ be the set of all vertices that have at most $\delta n$ incident edges in $H$. Then, for large enough $n$,
    \begin{align*}
        Q_n[V_n\backslash (W \cup L)] \subseteq \cA^{(\ell)}(H^+;\, W^-).
    \end{align*}
\end{proposition}

\begin{proof}
    It suffices to show that, for any $v \in  X\setminus (W \cup L)$ and its $Q_n$-neighbour $u\in V_n\backslash (W\cup L)$, we can activate the edge $\{u,v\}$. 
    Note that $X\cup W$ is $(2\ell', d_1 + d_2)$-scattered.

    Set $V^{(0)}:=X\setminus(W\cup L)$ and $U^{(0)} := V_n\setminus (W\cup X)$. We define sets $V^{(i)}$ and $U^{(i)}$, $i\geq 1$, iteratively and halt once $V^{(i)}=\varnothing$.
    At every iteration $i$, we take an arbitrary vertex $v_i\in V^{(i-1)}$, show that all edges between this vertex and $U^{(i-1)}$ get activated, and move $v_i$ from $V^{(i-1)}$ to $U^{(i-1)}$. So, $V^{(i)}=V^{(i-1)}\setminus v_i$ and $U^{(i)}=U^{(i-1)}\cup v_i$. Since initially $V^{(0)}$ and $U^{(0)}$ are disjoint and all edges in $Q_n[U^{(0)}]$ get activated, we get that the same is true for every $i$:
    \begin{itemize}
    \item $U^{(i)}\cap V^{(i)}=\varnothing$;
    \item all edges in $Q_n[U^{(i)}]$ get activated.
    \end{itemize}
    Thus, as soon as $V^{(i)}=\varnothing$, we have $U^{(i)}\supseteq V_n\setminus(W\cup L)$, and this completes the proof of the proposition. It remains to justify the update process.

    Assume the disjoint sets $V^{(i-1)},U^{(i-1)}$ with the fully activated $Q_n[U^{(i-1)}]$ have been constructed. Choose $v_i \in V^{(i-1)}\subset V^{(0)}$. We only need to show that, for every vector $e_j$ such that $u:=v_i\oplus e_j\in U^{(i)}\supseteq U^{(0)}$, the edge $\{v_i,u\}$ gets activated. Fix such an $e_j$. 
    
    Since $v_i\notin L$, $\mathrm{deg}_H(v_i)\geq\delta n$. Since $X\cup W$ is $(2\ell',d_1+d_2)$-scattered, $v_i$ has at most $d_1+d_2$ neighbours in this set. Thus, $v_i$ has at least $\delta n - d_1 - d_2$ neighbours in $U^{(0)}$ in the graph $H$; the corresponding edges are initially active. Since $X\cup W$ is $(2\ell',d_1+d_2)$-scattered, $U^{(i-1)}\supseteq V_n\setminus (W\cup X)$, and since $n$ is large, there exist $j_1,\ldots,j_{\ell-1}\in[n]\setminus j$ such that 
    \begin{itemize}
    \item the edges $\{v_i,v_i\oplus e_{j_1}\},\ldots,\{v_i,v_i\oplus e_{j_{\ell-1}}\}$ belong to $H$, and therefore they are active,
    \item the vertices $u\oplus (\bigoplus_{t\in T}e_{j_t})$, for all non-empty subsets $T\subset[\ell-1]$, belong to $U^{(i-1)}$, and therefore, by the induction assumption, for all (not necessarily non-empty) subsets $T\subset[\ell-1]$, the edges $\left\{u\oplus (\bigoplus_{t\in T}e_{j_t}),u\oplus e_{j_1}\oplus (\bigoplus_{t\in T}e_{j_t})\right\},\ldots,\left\{u\oplus (\bigoplus_{t\in T}e_{j_t}),u\oplus e_{j_{\ell-1}}\oplus (\bigoplus_{t\in T}e_{j_t})\right\}$ are active,
    \item the vertices $v_i\oplus (\bigoplus_{t\in T}e_{j_t})$, for all non-empty $T\subset[\ell-1]$, belong to $U^{(i-1)}$, and therefore, by the induction assumption, for all non-empty $T\subset[\ell-1]$, the edges $\left\{v_i\oplus (\bigoplus_{t\in T}e_{j_t}),v_i\oplus e_{j_1}\oplus (\bigoplus_{t\in T}e_{j_t})\right\},$ $\ldots,\left\{v_i\oplus (\bigoplus_{t\in T}e_{j_t}),v_i\oplus e_{j_{\ell-1}}\oplus (\bigoplus_{t\in T}e_{j_t})\right\}$ are active as well; similarly, the remaining matching edges $\left\{v_i\oplus (\bigoplus_{t\in T}e_{j_t}),u\oplus (\bigoplus_{t\in T}e_{j_t})\right\}$ are active.
    \end{itemize}
    In the $\ell$-dimensional subcube based at $v_i$ and generated by $e_{j_1},\ldots,e_{j_{\ell-1}},e_j$, the only possibly non-active edge is $\{v_i,u\}$. Thus, it gets activated as well. This completes the proof of the proposition.
 
\end{proof}

\begin{proposition}\label{prop:combined}
    Let $p\geq 0.49$ and let $\mathbf{Q}\sim\mathcal{Q}_{n,p}$. Fix integers $\ell'\geq\ell$ and $d\geq 1$. Let $Q'\subset Q_n$ be a subcube of dimension $m=m(n)=\omega(1)$ with a fixed direction $j\in[n]$ and let $Q'' := Q' \oplus e_j$.
    Let $W\subseteq V(Q' \cup Q'')$ be a $(2\ell',d)$-scattered set and $X\subset V(Q')$ be a $(2\ell',1)$-scattered set. Consider the graph $H:=Q'[V(Q')\setminus(W\cup X)]$ and let $\mathbf{Q}''=\mathbf{Q}[V(Q'\cup Q'')]\setminus E(Q')$ consist of random edges in $Q''$ and in the matching between $Q',Q''$. Then,
    \begin{align*}
        \mathbb{P}\biggl((Q' \cup Q'')\biggl[V(Q'\cup Q'')\setminus (W\cup X \cup \mathbf{L}(Q''))\biggr] \subseteq \cA^{(\ell)}\biggl((H\cup \mathbf{Q}'')^+;\,W^-\biggr)\biggr)=1 - \exp\left(-\Omega\left(m^{3^{-\ell}}\right)\right).
    \end{align*}
\end{proposition}

The proof of~\cref{prop:combined} is by induction on $\ell$. Assuming that it holds for $\ell-1$, we will use the fact that it implies~\cref{lem:phase_1}~and~\cref{lem:phase_2} for the $Q_{\ell-1}$-process which, in turn, imply~\cref{lem:main_hit} for the $Q_{\ell-1}$-process, whenever $\ell\geq 3$. In the case of $\ell=2$, we can rely on~\cref{lem:main_hit} for the $Q_1$-process since it is trivial. Therefore, in order to preserve the logic of the argument, we first demonstrate that \cref{prop:reduce_to_L_delta} and \cref{prop:combined} imply the lemmas, and then get back to the proof of~\cref{prop:combined}.

\subsection{Proof of~\cref{lem:phase_1}}
\label{sc:lm1-proof}

We split the activation process into three phases.

\vspace{0.15cm}

\noindent{\it Phase 0} finds a $\log\log\log n$-dimensional subcube in $Q_n$ which is initially active.\footnote{Hereinafter, we omit floor functions for the sake of brevity.}
Start from the vertex $0^n$, set $S^+(0):=\varnothing$, $Q^{(0)}(0):=0^n$, and $j_0:=0$, and at each step $i\in[\log\log\log n]$ reveal $n^{1/3}$ coordinates and find $j_{i-1}<j_i\leq j_{i-1}+n^{1/3}$ such that $Q^{(0)}(i):=Q^{(0)}(i-1)\cup(Q^{(0)}(i-1)\oplus e_{j_i})\subset\mathbf{Q}$ and all edges between $Q^{(0)}(i-1)$ and $Q^{(0)}(i-1)\oplus e_{j_i}$ belong to~$\mathbf{Q}$. Set $S^+(i):=S^+(i-1)\cup\{j_i\}$. The probability that at least one step fails is at most $$
\sum_{i=1}^{\log\log\log n}\left(1-p^{i\cdot 2^{i-1}-(i-1)\cdot 2^{i-2}}\right)^{n^{1/3}}\leq\log\log\log n\left(1-2^{-\log\log\log n\cdot\log\log n}\right)^{n^{1/3}}=\exp\left(-n^{1/3-o(1)}\right).
$$ 
We denote the final fully activated subcube by $Q^{(0)}$. Recall we also get the set $S^+_0:=S^+(\log\log\log n)$. Both $Q^{(0)}$ and $S^+_0$ will get extended in the next phase.

\vspace{0.15cm}

\noindent{\it Phase 1} makes $n^{10^{-\ell}}-\log\log\log n$ further steps. At each of these steps, we reveal $n^{1/3}$ new coordinates, as in Phase 0. However, in contrast to Phase 0, during this phase, initially active edges do not suffice, and we essentially use the $W$-avoiding process. 

Initially we set $Q^{(1)}(0):=Q^{(0)}$, $X(0):=\varnothing$, $S^+(0):=S^+_0$, and $j_0:=n^{1/3}\log\log\log n$. Observe $X(0)$ is $(2\ell',1)$-scattered and has size less than $1.415^{\log\log\log n}$.
At each step $i\in\left[n^{10^{-\ell}}-\log\log\log n\right]$, we find by induction, a $j_i$ such that $j_{i-1}<j_i\leq j_{i-1}+n^{1/3}$ and, letting $Q^{(1)}(i):=Q^{(1)}(i-1)\cup(Q^{(1)}(i-1)\oplus e_{j_i})$, we get that $X(i):=X(i-1)\cup \mathbf{L}(Q^{(1)}(i-1)\oplus e_{j_i})$ is $(2\ell',1)$-scattered, has size at most $1.415^{\log\log\log n+i}$, and
\begin{equation}
Q^{(1)}(i)\biggl[V\left(Q^{(1)}(i)\right)\setminus (W\cup X(i))\biggr] \subseteq \cA^{(\ell)}\biggl(\left(Q^{(1)}(i)\cap\mathbf{Q}\right)^+;\,W^-\biggr).
\label{eq:ind-lm1}
\end{equation}
Let us show that such a $j_i$ exists with probability $1-\exp(-\omega(n^{1/3}))$, 
 assuming that $Q^{(1)}(i-1)$ and $X(i-1)$ satisfy the induction hypothesis.
Assuming the set $X(i-1)$ is $(2\ell',1)$-scattered and has size at most $1.415^{\log\log\log n+i-1}$, \cref{prop:scattered_X} implies that, for every $j\in(j_{i-1},j_{i-1}+n^{1/3}]$, the set $X(i-1)\cup \mathbf{L}(Q^{(1)}(i-1)\oplus e_{j})$ is $(2\ell',1)$-scattered and has size at most $1.415^{\log\log\log n+i}$ whp.
Moreover, assuming~\eqref{eq:ind-lm1} holds for $i-1$,~\cref{prop:combined} implies that it holds for $i$ whp. Then, given the existence of $j_1,\ldots,j_{i-1}$, the probability that the required $j_i$ exists is at least $1-(o(1))^{n^{1/3}}=1-\exp(-\omega(n^{1/3}))$. Set $S^+(i):=S^+(i-1)\cup\{j_i\}$.

By the end of Phase 1, assuming that Phase 0 was successful, with probability $1-\exp(-\omega(n^{1/3}))$, we have 
\begin{itemize}
\item a $(2\ell',1)$-scattered set $X^{(1)}:=X\left(n^{10^{-\ell}}-\log\log\log n\right)$ of size at most $1.415^{n^{10^{-\ell}}}$,
\item a subcube $Q^{(1)}:=Q^{(1)}\left(n^{10^{-\ell}}-\log\log\log n\right)$ where all edges that do not touch $W\cup X^{(1)}$ are activated, and 
\item a set $S^+:=S^+\left(n^{10^{-\ell}}\right)\subset\left[n^{1/3+10^{-\ell}}\right]$ of size $n^{10^{-\ell}}$.
\end{itemize}

\vspace{0.15cm}

\noindent{\it Phase 2.} Here, we reveal all the remaining coordinates. The number of coordinates that we reveal almost coincides with the number of steps, and the set of extra revealed coordinates constitutes the set $S^-$.

Initially $Q^{(2)}(0):=Q^{(1)}$, $X^{(2)}(0):=X^{(1)}$, and $j_0:=n^{1/3+10^{-\ell}}$.
For every $i\geq 1$, assume we have constructed a forbidden $(2\ell',1)$-scattered set $X^{(2)}(i-1)$ of size at most $1.415^{n^{10^{-\ell}}+i-1}$ and the subcube $Q^{(2)}(i-1)\cong Q_{n^{10^{-\ell}}+i-1}$ with all edges that do not touch $W\cup X^{(2)}(i-1)$ being active. Find the {\it smallest} $j_i>j_{i-1}$ such that the subcube $Q^{(2)}(i):=Q^{(2)}(i-1)\cup(Q^{(2)}(i-1)\oplus e_{j_i})$ has all edges that do not touch $W\cup X^{(2)}(i)$ activated (i.e.,~\eqref{eq:ind-lm1} holds for this phase) and the set $X^{(2)}(i):=X^{(2)}(i-1)\cup\mathbf{L}(Q^{(2)}(i-1)\oplus e_{j_i})$ is $(2\ell',1)$-scattered and has size at most $1.415^{n^{10^{-\ell}}+i}$. Let $S^-$ be the set of all $j\in\left(n^{1/3+10^{-\ell}},n\right]$ such that, for some $i$, we have $j_{i-1}<j<j_i$ or $j_{i-1}<j\leq n$ and $j_i$ does not exist. By~\cref{prop:scattered_X}~and~\cref{prop:combined}, letting $k=n^{3^{-\ell}-30^{-\ell}}$,
$$
 \mathbb{P}(|S^-|>k)\leq\mathbb{P}\left(\mathrm{Bin}\left(n,\exp\left(-\Omega\left(n^{30^{-\ell}}\right)\right)\right)>k\right)\leq{n\choose k}\cdot\exp\left(-\Omega\left(k\cdot n^{30^{-\ell}}\right)\right)=\exp\left(-\Omega\left(n^{3^{-\ell}}\right)\right).
$$


By the end of Phase 2, we have a $(2\ell',1)$-scattered set $X^{(2)}:=X^{(2)}(i_{\mathrm{last}})$, where $i_{\mathrm{last}}$
 is the last step, and a subcube $Q^{(2)}:=Q^{(2)}(i_{\mathrm{last}})$ where all edges that do not touch $W\cup X^{(2)}$ are activated. Then $Q^{(2)}=Q_{S^+,S^-}^0$.
 \cref{prop:reduce_to_L_delta} immediately implies that all edges in $Q^{(2)}$ that do not touch $W\cup\mathbf{L}\left(Q_{S^+,S^-}^0\right)$ get activated, completing the proof.

\subsection{Proof of \cref{lem:phase_2}}
\label{sc:lm2-proof}


The proof resembles Phase 2 in the proof of~\cref{lem:phase_1}, but here we succeed at every step. Indeed, start with $Q(0):=Q_{S^+,S^-}^0$ and $X(0):=\mathbf{L}\left(Q^0_{S^+,S^-}\right)$. 
Let the set of the fixed directions of $Q(0)$ be $S^-\cup\left[n^{1/3+10^{-\ell}}\right]\setminus  S^+
=\{j_1,\ldots,j_{n-m}\}$. For every $i\in[n-m]$, assume we have constructed a forbidden $(2\ell',1)$-scattered set $X(i-1)$ of size at most $1.415^{m+i-1}$ and the subcube $Q(i-1)\cong Q_{m+i-1}$ with all edges that do not touch $W\cup X(i-1)$ being active. By~\cref{prop:scattered_X}, the set $X(i):=X(i-1)\cup\mathbf{L}(Q(i-1)+e_{j_i})$ is $(2\ell',1)$-scattered and has size at most $1.415^{m+i}$ with probability $1-\exp(-\Omega(n))$. Moreover, by~\cref{prop:combined}, the subcube $Q(i):=Q(i-1)\cup(Q(i-1)\oplus e_{j_i})$ has all edges that do not touch $W\cup X(i)$ activated with probability $1-\exp\left(-\Omega\left(n^{3^{-\ell}}\right)\right).$ 
When this process is complete, we get that all edges of $Q_n$ that do not touch $W\cup\mathbf{L}$ get activated with probability $1-\exp\left(-\Omega(n^{3^{-\ell}})\right)$, due to \cref{prop:reduce_to_L_delta}, as required.

\subsection{Proof of~\cref{prop:combined}}

We show that edges between $Q'$ and $Q''$ get activated and then, using these edges, the edges in $Q''$ get activated. The main technical challenge here is to complete the first part --- to activate the matching between $Q'$ and $Q''$. This is stated as a separate lemma below whose proof is postponed to~\cref{sc:lemma-3}.

\begin{lemma}\label{lem:edges_between_hit}
    In the setting of~\cref{prop:combined}, with probability $1 - e^{-\Omega(m)}$,
  each edge connecting $V(Q') \backslash (W \cup X)$ and $V(Q'') \backslash (\mathbf{L}(Q'') \cup W)$ can be activated in the $W$-avoiding $Q_{\ell}$-process.
\end{lemma}

The rest of this section derives~\cref{prop:combined} from~\cref{lem:edges_between_hit}.

As we mentioned, the proof of~\cref{prop:combined} uses induction in $\ell$. More precisely, for $\ell\geq 3$, we assume the validity of \cref{prop:combined} for $\ell-1$, all $\ell'\geq\ell-1$, and $d\geq 1$. Recall that~\cref{lem:phase_1}~and~\cref{lem:phase_2} and, therefore,~\cref{lem:main_hit} follow for all these parameter values. For $\ell=2$, we rely on the trivial statement of ~\cref{lem:main_hit} for a $1$-dimensional hypercube $Q_{\ell-1}=Q_1$.

First, by~\cref{lem:edges_between_hit}, all edges between $V(Q') \backslash (W \cup X)$ and $V(Q'') \backslash (\mathbf{L}(Q'') \cup W)$ get activated with probability $1-e^{-\Omega(m)}$. Note that these edges avoid the set
\begin{equation}
 \widetilde W:=(V(Q'') \cap W) \cup X'' \cup \mathbf{L}(Q'') \cup W'',\quad\text{where }
 X''=X\oplus e_j\text{ and }W''=(W\cap V(Q'))\oplus e_j.
 \label{eq:tilde-W}
\end{equation}
Let us show that all edges of $Q''$ that avoid $\widetilde{W}$ get activated. Since the matching between $Q''\setminus(W \cup X'' \cup W''\cup\mathbf{L}(Q''))$ and $Q'\setminus(W\cup X)$ is active, it suffices to prove that all the requested edges of $Q''$ get activated in the $( W \cup X'' \cup W'')$-avoiding $Q_{\ell-1}$-process.

Since $W$ is $(2\ell', d)$-scattered, we get that $(W\cap V(Q'')) \cup W''$ is $(2\ell', 2d)$-scattered.
Since $X$ is $(2\ell',1)$-scattered, we have that $X''$ is $(2\ell',1)$-scattered as well,  and hence $(W\cap V(Q''))\cup X''\cup W''$ is $(2\ell', 2d + 1)$-scattered. Finally, by~\cref{prop:scattered_X}, with probability $1-\exp(-\Omega(m))$, the set $\mathbf{L}(Q'')$ is $(2\ell',1)$-scattered and therefore the set $\widetilde{W}$ is $(2\ell',2d+2)$-scattered.

For $\ell \geq 3$, by the induction hypothesis, \cref{lem:main_hit} holds with $\ell - 1$ and the forbidden set $(W\cap V(Q''))\cup X''\cup W''$. Thus, for any $(2\ell',1)$-scattered set $L\subset V(Q'')$, with probability $1-\exp\left(-\Omega\left(m^{3^{-\ell}}\right)\right)$,  all edges of $Q''$ that do not touch $\widetilde{W}\cup L$ get activated in the $(W\cup X''\cup W''\cup L)$-avoiding $Q_{\ell - 1}$-process on $Q''$ (and therefore in the $W$-avoiding process as well). For $\ell=2$, the same event holds trivially with probability 1. We cannot use these probability estimates immediately since the $Q_{\ell-1}$-processes may touch vertices of $\mathbf{L}(Q'')$ and then they cannot be completed via matchings to $Q_{\ell}$-processes. Nevertheless, vertices of small degree are less likely to be involved in the process, and therefore, as we show below, Harris's inequality implies the existence of a $\mathbf{L}(Q'')$-avoiding process, which suffices for our goals.

For a $(2\ell',1)$-scattered set $L\subset V(Q'')$, denote by $\mathcal{B}(L)$ the event that all edges of $Q''$ that do not touch $W\cup X''\cup W''\cup L$ get activated in the $(W\cup X''\cup W''\cup L)$-avoiding $Q_{\ell - 1}$-process on $Q''$. This event is increasing in the edges that do not touch $W\cup X''\cup W''\cup L$.  Now, let $E$ be a set of edges that touch $L$ such that every vertex in $L$ has degree at most $\delta n$. Let $\mathcal{E}(L,E)$ be the event that $E$ is exactly the set of edges of $\mathbf{Q}[V(Q'')]$ that touch $L$. Subject to $\mathcal{E}(L,E)$, the event $\mathbf{L}(Q'')=L$ is increasing in the edges that do not touch $L$. Moreover, the events $\mathcal{B}(L)$ and $\mathcal{E}(L,E)$ are independent.

By Harris's inequality (\cref{th:Harris}), 
\begin{align*}
 \mathbb{P}(\mathcal{B}(\mathbf{L}(Q'')))&=\sum_{L,E}\mathbb{P}(\mathcal{B}(L)\mid \mathcal{E}(L,E)\wedge\{\mathbf{L}(Q'')=L\})\cdot\mathbb{P}(\mathcal{E}(L,E)\wedge\{\mathbf{L}=L\})\\
 &\geq
 \sum_{L,E}\mathbb{P}(\mathcal{B}(L))\cdot\mathbb{P}(\mathcal{E}(L,E)\wedge\{\mathbf{L}(Q'')=L\})\geq\min_L\mathbb{P}(\mathcal{B}(L)).
\end{align*}
Therefore, the event $\mathcal{B}(\mathbf{L}(Q''))$ holds with probability $1-\exp\left(-\Omega\left(m^{3^{-\ell}}\right)\right)$, as needed.

Summing up, with probability $1-\exp\left(-\Omega\left(m^{3^{-\ell}}\right)\right)$, all edges of $Q'\cup Q''$ that do not touch $W\cup W''\cup X\cup X''\cup\mathbf{L}(Q'')$ get activated. Since $W$ is $(2\ell',d)$-scattered and $X$ is $(2\ell',1)$-scattered, the sets $W''$ and $X''$ are $(2\ell',d)$- and $(2\ell',1)$-scattered, respectively, and therefore $W''\cup X''$ is $(2\ell',d+1)$-scattered. Assuming that all edges of $Q''$ that avoid $\widetilde{W}$ are activated in a $W$-avoiding process, we get that, by~\cref{prop:reduce_to_L_delta} (applied in $Q''\cong Q_m$), all edges of $Q''$ that avoid $(V(Q'')\cap W)\cup\mathbf{L}(Q'')$ can be activated as well. Thus, all edges of $Q'\cup Q''$ that do not touch $W\cup X\cup \mathbf{L}(Q'')$ get activated with the same probability, completing the proof of the proposition.

\subsection{Proof of~\cref{lem:edges_between_hit}}
\label{sc:lemma-3}

Recall the set $\widetilde W$ defined in~\eqref{eq:tilde-W}. This is a subset of $Q''$ that contains endpoints of all edges between $Q'$ and $Q''$ excluded in the statement of the lemma. So, we need to prove that all edges in the perfect matching between $V(Q')\setminus(\widetilde W\oplus e_j)$ and $V(Q'')\setminus \widetilde W$ get activated.

Since the set $W$ is $(2\ell',d)$-scattered, we get that sets $W\cap Q''$ and $W''$ are $(2\ell',d)$-scattered. Similarly, since $X$ is $(2\ell',1)$-scattered, the set $X''$ is $(2\ell',1)$-scattered as well. Therefore the set $\widetilde W\setminus\mathbf{L}(Q'')$ is $(2\ell',2d+1)$-scattered. Also, by~\cref{prop:scattered_X}, with probability $1-\exp(-\Omega(m))$, the set $\mathbf{L}(Q'')$ is $(2\ell',1)$-scattered.
In particular, with this probability, each vertex in $\mathbf{Q}[V(Q'')\setminus \widetilde W]$ has degree at least $\delta m-O(1)$.\\

\noindent {\bf We start from the easy case of $\ell=2$.} Note that it suffices to prove that, for every connected component in $\mathbf{\widetilde Q}:=\mathbf{Q}[V(Q'')\setminus \widetilde W]$ there exists an edge of $\mathbf{Q}$ between this connected component and its projection onto $Q'$. Indeed, in order to activate the edge between a vertex  $u\in V(Q'')\setminus \widetilde W$ and its projection $u\oplus e_j$, find a vertex $v$ in the connected $\mathbf{\widetilde Q}$-component that $u$ belongs to such that $\{v,v\oplus e_j\}\in\mathbf{Q}$. Let $(v=u_0u_1\ldots u_s=u)$ be a path between $v$ and $u$ in this connected component. Then, by induction, each edge $\{u_{i},u_i\oplus e_j\}$ can be activated since it creates a $Q_2$ on $u_{i-1},u_i, u_i\oplus e_j,u_{i-1}\oplus e_j$.

Since $Q''$ does not have triangles and any two vertices have at most two common neighbours, we get that any vertex in $\mathbf{\widetilde Q}$ has at least $\frac{1}{3}(\delta m)^2$ vertices at distance 2. Then, the probability that there exists $u$ in $\mathbf{\widetilde Q}$ such that every $v$ in $V(\mathbf{\widetilde Q})\cap\mathcal{B}_2(u)$ does not have a $\mathbf{Q}$-neighbour in $Q'$ is at most $2^m (1-p)^{(\delta m)^2/3}\leq 2^{m-(\delta m)^2/4}=e^{-\Omega(m^2)}$, completing the proof.\\

\noindent {\bf Let $\ell\geq 3.$} 
 Fix $u\in Q''$ such that $u\notin W\cup X''\cup W''$. Without loss of generality, assume $Q''$ is generated by $e_1,\ldots,e_m$ and $u$ is its origin.
Expose all edges in $\mathbf{Q}[V(Q'')]$ that touch $u$ and assume $u\notin\mathbf{L}(Q'')$. Without loss of generality, $u$ has at least $\delta m/2$ neighbours $u\oplus e_i$ among the first $m/2$ directions, i.e. such that $i\in[m/2]$.
Let $\mathcal{N}$ be the set of such neighbours.
For any set $U\subset\mathcal{N}$ of size $\ell-1$, let $\mathcal{E}_U$ be the event that the $(\ell-1)$-subcube based at $u$ and generated by vectors from $u\oplus U$ is in $\mathbf{Q}$, i.e. the copy $Q_U\cong Q_{\ell-1}$ with vertices $u\oplus\left(\bigoplus_{v\in I}(u\oplus v)\right)$, $I\subset U$, belongs to $\mathbf{Q}$. In particular, 
$$
\mathbb{P}(\cE_U)=p^{(\ell-1)2^{\ell-2}-(\ell-1)}=:q.
$$
Moreover, two events $\cE_{U_1},\cE_{U_2}$ are dependent if and only if $|U_1\cap U_2|\geq 2$.

Let $\xi=\xi(u)$ be the number of sets $U$ satisfying $\mathcal{E}_U$. By Janson's inequality~\eqref{eq:Janson},
$$
 \mathbb{P}\left(\xi<\frac{1}{2}{\delta m/2\choose \ell-1}q\right)\leq\exp\left(-\Theta\left(\frac{m^{2(\ell-1)}}{m^{\ell-1}m^{\ell-3}}\right)\right)=\exp(-\Theta(m^2)).
$$
Note that each edge $\{u,v\}$, $v\in\mathcal{N}$, belongs to at most $m^{\ell-2}$ such subcubes $Q_{\ell-1}$. Thus, the event $\xi=\Theta(m^{\ell-1})$ implies $u$ belongs to $\Theta(m)$ edge-disjoint subcubes. Let $\varepsilon>0$ be small enough. With probability $1-\exp(-\Theta(m^2))$,  $u$ belongs to $\varepsilon m$ edge-disjoint subcubes $Q_U\subset\mathbf{Q}$.

Let $Q''_0\subset Q''$ be the subcube generated by $e_1,\ldots,e_{m/2}$ and based at $u$. Expose the ball of radius $\ell-1$ around $u$ in $\mathbf{Q}[V(Q''_0)]$. In particular, we exposed all $Q_U$, as above. Let $ Q^{(1)},\ldots, Q^{(\varepsilon m)}\cong Q_{\ell-1}$ be edge disjoint subcubes that contain $u$, and generated by some $\ell-1$ vectors from $e_1,\ldots,e_{m/2}$. For every $Q^{(i)}$, every vertex $v\in V(Q^{(i)})$, and every set $U\subset[m]\setminus[m/2]$ of size $\ell-1$, let $\mathcal{\hat E}_U(v)$ be the event that all edges of the copy $Q_U\cong Q_{\ell-1}$ with vertices $v\oplus\left(\bigoplus_{i\in I} e_i\right)$, $I\subset U$, belong to $\mathbf{Q}$, and also the matching between $Q_U$ and $Q_U\oplus e_j$ belongs to $\mathbf{Q}$, except for the edge $\{v,v\oplus e_j\}$ at the origin. Then, 
$$
\mathbb{P}(\mathcal{\hat E}_U(v))=p^{(\ell-1)2^{\ell-2}+2^{\ell-1}-1}.
$$
Here, two events $\mathcal{\hat E}_{U_1}(v)$, $\mathcal{\hat E}_{U_2}(v)$ are dependent, if $U_1,U_2$ have at least one element in common. As above, by Janson's inequality, the probability that there exists $U$ satisfying $\mathcal{\hat E}_U(v)$ is $1-\exp(-\Theta(m))$. Then, by the union bound, with probability $1-\exp(-\Theta(m))$, for every $v\in Q^{(i)}\setminus u$, there exists $U\subset [m]\setminus[m/2]$ satisfying $\mathcal{\hat E}_U(v)$. Denote the latter event by $\mathcal{\hat E}^{(i)}$. Since, for different $i$ and $j$, the subcubes $Q^{(i)}$ and $ Q^{(j)}$ share only the vertex $u$, we get that the subcubes that describe events $\mathcal{\hat E}^{(i)}$ and $\mathcal{\hat E}^{(j)}$ are vertex-disjoint. Therefore, the events $\mathcal{\hat E}^{(1)},\ldots,\mathcal{\hat E}^{(\varepsilon m)}$ are independent, and then the probability that the number of $i$ satisfying $\mathcal{\hat E}^{(i)}$ is $o(m)$ equals $\exp(-\Theta(m^2))$. Since the set $(V(Q'')\cap W)\cup X''\cup W''$ is $(2\ell',2d+1)$-scattered, assuming $\varepsilon>0$ is small enough, we get that, with probability $1-\exp(-\varepsilon m^2)$, the vertex $u$ belongs to at least $\varepsilon^2 m$ edge-disjoint subcubes $Q_U\subset\mathbf{Q}''\setminus(W\cup W''\cup X'')$, and, for each such $Q_U$ and for every its vertex $v\neq u$, the edge $\{v,v\oplus e_j\}$ is extended to a copy of $Q_{\ell}$ with one missing edge $\{v,v\oplus e_j\}$, given $u\notin\mathbf{L}(Q'')$. By the union bound, with probability $1-\exp(-\Theta(m))$, the same is true for every vertex $u$.

Recall $\mathbf{L}(Q'')$ is $(2\ell',1)$-scattered with probability $1-\exp(-\Theta(m))$, due to~\cref{prop:scattered_X}. Therefore, with probability $1-\exp(-\Theta(m))$, every vertex $u$ in $V(Q'')\setminus\widetilde{W}$ belongs to a subcube $Q_U\subset\mathbf{Q}''\setminus\widetilde{W}$ such that, for every its vertex $v\neq u$, the edge $\{v,v\oplus e_j\}$ is extended to a copy of $Q_{\ell}$ which is entirely inside $(Q'\setminus(\widetilde{W}\oplus e_j))\cup(Q''\setminus\widetilde{W})$ and has all edges inside $\mathbf{Q}$ with the possible exception of the edges in $Q'$ and the edge $\{v,v\oplus e_j\}$. Thus, all edges $\{v,v\oplus e_j\}$, over all $v\in Q_U\setminus u$, get activated. Therefore, the $\ell$-cube based at $u$ and generated by vectors from $u\oplus U$ and the vector $e_j$, has all its edges active with the possible exception of the edge $\{u,u\oplus e_j\}$. So this edge gets activated as well, completing the proof.

\section{Stars}
\label{sc:stars}

Determining the asymptotic behaviour of $p_c(Q_n,F)$ for arbitrary
graphs $F$ with minimum degree $\delta(F)=1$ appears to be a
challenging problem, which we leave open.

\begin{question}
Let $F$ be a fixed subgraph of a hypercube with $\delta(F)=1$.
What is the asymptotic behaviour of $p_c(Q_n,F)$ as $n\to\infty$?
\end{question}

A natural starting point is to consider stars. Clearly, if $A_0$
contains at least one edge, then $\langle A_0\rangle_{K_{1,2}}=Q_n$,
and hence
\[
    p_c(Q_n,K_{1,2})=\Theta(2^{-n}/n).
\]
However, even the case of the $3$-star $K_{1,3}$ presents a
non-trivial challenge, which we resolve in this paper.

Observe that, for $F=K_{1,\ell}$ with $\ell\geq 3$, the activation
rule admits a simple formulation in terms of vertices. If, at time
$t$, a vertex $v$ is incident to at least $\ell-1$ active edges,
then all edges incident to $v$ are active at time $t+1$. Intuitively, one might expect the following activation mechanism
to be the most efficient. Fix a vertex $v$ and consider a full
$(\ell-1)$-ary tree $T\subseteq Q_n$ rooted at $v$. The tree $T$
need not be perfect, but we require that every edge joining a leaf
to its parent be initially active. Clearly, the existence of such
a tree guarantees that all edges incident to $v$ eventually become
active.

Let us now focus on the case $\ell=3$. A standard union bound
shows that the threshold for the existence of such a tree on
$\Theta(n)$ vertices is $\Omega(n^{-2})$. On the other hand, under
the assumption that activation proceeds via such trees, an
argument in the spirit of the Aizenman--Lebowitz lemma shows
that, for $p=O(n^{-2})$, percolation would
require the existence of a tree on $\Theta(n)$ vertices whp. This
suggests a lower bound of $\Omega(n^{-2})$ on
$p_c(Q_n,K_{1,3})$.

Although this heuristic may well yield the correct order of
magnitude for high-girth expanders, it turns out to be strikingly
misleading in the hypercube. Indeed, as we show below, the actual
critical probability $p_c(Q_n,K_{1,3})$ is considerably smaller.

Let $p_c(\ell)$ be the critical probability for the $\ell$-neighbour process on $Q_n$. Bologh, Bollob\'{a}s, and Morris~\cite{BBM2010} proved that $p_c(2)=\Theta(2^{-2\sqrt{n}}/n^2)$. Recently, Chen and Yang~\cite{resolution} proved that $-\log p_c(\ell)=\Theta(n^{2^{1-\ell}})$ for all $\ell\geq 2$. The following coupling lemma implies the same bound for the $K_{1,\ell+1}$-process: 
$$
-\log p_c(Q_n,K_{1,\ell+1})=\Theta\left(n^{2^{1-\ell}}\right).
$$

\begin{lemma}
\label{lm:coupling}
For every $\ell\geq 2$,
$$
 \frac{p_c(\ell)}{n}\leq p_c(Q_d,K_{1,\ell+1})\leq (p_c(\ell))^{1/\ell}.
$$
\end{lemma}

\begin{proof}
Choose directions of edges of $Q_n$ such that every vertex has at least $\ell$ outgoing edges. 

Take $p\geq (p_c(\ell))^{1/\ell}$ and sample $\mathbf{Q}\sim\mathcal{Q}_{n,p}$. For every vertex, choose arbitrarily $\ell$ outgoing edges in the directed version of $Q_n$. Call a vertex active if all its $\ell$ assigned edges belong to $\mathbf{Q}$. For every vertex, the probability that it is active is exactly $p_c(\ell)$, and these events are independent. Let $A$ be the set of active vertices. If $A$ activates $V_n$ in the $\ell$-neighbourhood process, then $\mathbf{Q}$ activates $Q_n$ in the $K_{1,\ell+1}$-process. Since there exists a coupling $A\supseteq\mathbf{V}$, where $\mathbf{V}$ is a $p$-binomial subset of $V_n$, we get that $\mathbb{P}(\langle\mathbf{Q}\rangle_{K_{1,\ell+1}}=Q_n)\geq 1/2$ implying the desired inequality $p_c(Q_d,K_{1,\ell+1})\leq (p_c(\ell))^{1/\ell}$. 

To prove the second inequality, set $q:=p_c(Q_d,K_{1,\ell+1})$, take $p=nq$, and sample $\mathbf{Q}\sim\mathcal{Q}_{n,q}$. Let us call a vertex active if it has at least one outgoing edge in $\mathbf{Q}$. Then, each vertex is active with probability at most $1-(1-q)^n\leq 1-(1-p/n)^n<p$, and these events are independent. Let $A$ be the set of active vertices. Then, there exists a coupling $A\subset\mathbf{V}$, where $\mathbf{V}$ is a $p$-binomial subset of $V_n$. Let us show that if $\langle\mathbf{Q}\rangle_{K_{1,\ell+1}}=Q_n$, then $A$ activates $V_n$ in the $\ell$-neighbour process. Indeed, in the $K_{1,\ell+1}$-percolation process let us say that a vertex becomes rich when it is adjacent to at least $\ell$ active edges. Then, by induction, at every step of this process, whenever a new vertex $v$ becomes rich, it also becomes active in the corresponding $\ell$-neighbour process initiated at $A$:
either $v\in A$ and there is nothing to prove, or $v$ is adjacent to at least $\ell$ rich (and therefore active) vertices and thus becomes active, or $v$ is adjacent to $\ell-\ell'$ rich (and therefore active) vertices and has $\ell'$ extra active incident edges. All these active edges have second ends in $A$, thus $v$ becomes active as well. 
We conclude that $\mathbf{V}$ activates $V_n$ with probability at least $1/2$, implying $p_c(\ell)\leq nq$ and completing the proof.

\end{proof}

For the sake of self-containment, we give a substantially simpler proof of a weaker result that, in particular, establishes that $-\log p_c(Q_n,K_{1,3})=\Theta(\sqrt{n})$, albeit without determining the leading constant. Due to~\cref{lm:coupling}, it also gives a simple proof of $p_c(2)=2^{-\Theta(\sqrt{n})}$.

\begin{theorem}
\label{th:stars}
Let $\ell\geq 3$ be a fixed integer. For large enough $n$, we have
\begin{itemize}
\item $\log_2 p_c(Q_n,K_{1,\ell})\geq-5\sqrt{n}$;
\item $\log_2 p_c(Q_n,K_{1,\ell})\leq -(1/5)\cdot n^{1/(\ell-1)!}$.
\end{itemize}
In particular, $\log p_c(Q_n,K_{1,3})=-\Theta(\sqrt{n})$.
\end{theorem}


\subsection{Proof of the lower bound in \cref{th:stars}}

Let $p=2^{-5\sqrt{n}}$ and let $\mathbf{Q}\sim\mathcal{Q}_{n,p}$. Since the property of being $K_{1,\ell}$-activated is monotone in $\ell$, we get that $\langle\mathbf{Q}\rangle_{K_{1,\ell}}=Q_n$ implies $\langle\mathbf{Q}\rangle_{K_{1,3}}=Q_n$ for all $\ell\geq 3$. Therefore, it suffices to prove the lower bound for $\ell=3$.

Assume $\langle\mathbf{Q}\rangle_{K_{1,3}}=Q_n$. Let $V^{(0)}\subset V_n$ be the set of all vertices that have degree at least 2 in $\mathbf{Q}$. Consider the process $V^{(0)}\subset V^{(1)}\subset\ldots\subset V^{(m)}=V_n$, where every $V^{(i)}\setminus V^{(i-1)}$ has exactly one vertex $v^{(i)}$ and this vertex has two $Q_n$-neighbours $u_1^{(i)},u_2^{(i)}$ such that either $u_1^{(i)},u_2^{(i)}\in V^{(i-1)}$ or $u_1^{(i)}\in V^{(i-1)}$, $\{v^{(i)},u_2^{(i)}\}\in\mathbf{Q}$. Set $H^{(0)}:=(V^{(0)},\varnothing)$. For $i\geq 1$, let $V(H^{(i)})=V^{(i)}$ and $E(H^{(i)})$ be obtained from $E(H^{(i-1)})$ by adding one or two edges incident with $v^{(i)}$: for $j\in\{1,2\}$, $\{v^{(i)},u_j^{(i)}\}\in E(H^{(i)})$ whenever $u_j^{(i)}\in V^{(i-1)}$.

For a connected $H\subset Q_n$, the {\it cover} of $H$ is the inclusion-minimal subcube $Q'$ that contains $H$ as a subgraph. Note that every $H$ has a unique cover. We denote it by $\mathrm{cov}(H)$. We set $\mathrm{dim}(H):=\mathrm{dim}(\mathrm{cov}(H))$.

By Markov's inequality, $|V^{(0)}|=O_{\mathbb{P}}\left(|V_n|(np)^2\right)$. In particular, whp $|V^{(0)}|<|V_n|(np)^2\log\log n$. Since every connected component of $H^{(m)}$ has at least one vertex in $V^{(0)}$, whp $H^{(m)}$ has a connected component with at least $\frac{1/\log n}{(np)^2}>2^{5\sqrt{n}}$ vertices that do not belong to $V^{(0)}$. Any subcube $Q'\subset Q_n$ that contains this connected component has $\mathrm{dim}Q'>5\sqrt{n}$. 

Set $d:=\sqrt{n}$. Let us show an analogue of the Aizenman--Lebowitz property --- that there exist $t$ and a connected component in $H^{(t)}$ of dimension $\approx d$. Recall $\mathrm{dim}(H^{(0)})=0$. Let $t\geq 0$ be the first step when $H^{(t)}$ contains a connected component $H$ with $\mathrm{dim}(H)\geq d$. Then either $v^{(t)}\in V(H)$ has one neighbour in $H^{(t)}$ and $\mathrm{dim}(H\setminus v^{(t)})<d$, implying $\mathrm{dim}(H\setminus v^{(t)})\leq d$, or $H\setminus v^{(t)}$ has two connected components $C_1,C_2$ such that $u^{(t)}_1\in C_1$, $u^{(t)}_2\in C_2$, and $\max\{\mathrm{dim}(C_1),\mathrm{dim}(C_2)\}<d$. So we get that $\mathrm{dim}(H)<2d$. Denote $d':=\mathrm{dim}(H)$.

\begin{claim}
 At least $\frac{1}{2}(d'+2)$ edges that have a vertex in $H$ are initially active.
\end{claim}

\begin{proof}
We prove by induction that, for every $i\in\{0,1,\ldots,m\}$, and for every connected component $H$ of $H^{(i)}$, the sum of degrees in $\mathbf{Q}$ of vertices in $H$ is at least $\mathrm{dim}(H)+2$. (Actually, this statement holds deterministically for any set of initially active edges.)

The base of induction $i=0$ is trivial since every vertex of $V^{(0)}$ belongs to at least two active edges. Let $i\geq 1$ and let $H^{(i-1)}$ satisfy the induction hypothesis. Let $H$ be the connected component of $H^{(i)}$ that $v^{(i)}$ belongs to. The following cases are possible.

\begin{itemize}

\item If $v^{(i)}$ has degree one in $H^{(i)}$, then $\mathrm{dim}(H)\leq\mathrm{dim}(H\setminus v^{(i)})+1$. Moreover, $v^{(i)}$ has a positive degree in $\mathbf{Q}$. Therefore,
$$
\sum_{v\in V(H)}\mathrm{deg}_{\mathbf{Q}}(v)\geq 1+\sum_{v\in V(H)\setminus v^{(i)}}\mathrm{deg}_{\mathbf{Q}}(v)\geq 1+(\mathrm{dim}(H\setminus v^{(i)})+2)\geq\mathrm{dim}(H)+2.
$$

\item Let $v^{(i)}$ have degree two in $H^{(i)}$. If $H\setminus v^{(i)}$ is connected, then $\mathrm{dim}(H)=\mathrm{dim}(H\setminus v^{(i)})$, and there is nothing to prove. If $H\setminus v^{(i)}$ has two connected components $H_1$ and $H_2$, then $\mathrm{dim}(H)\leq\mathrm{dim}(H_1)+\mathrm{dim}(H_2)+2$. In this case,
$$
\sum_{v\in V(H)}\mathrm{deg}_{\mathbf{Q}}(v)\geq \sum_{v\in V(H_1)}\mathrm{deg}_{\mathbf{Q}}(v)+\sum_{v\in V(H_2)}\mathrm{deg}_{\mathbf{Q}}(v)\geq (\mathrm{dim}(H_1)+2)+(\mathrm{dim}(H_2)+2)\geq\mathrm{dim}(H)+2,
$$
completing the proof.
\end{itemize}

\end{proof}

It remains to show that whp, for every $d'\in[d,2d)$, there are no $d'$-dimensional subcubes in $Q$ with $d'/2$ active edges touching them. Fix $d'\in[d,2d)$ and a $d'$-dimensional subcube $Q'$. Let $d'=c'd$, where $c'\in[1,2)$. The probability that there are at least $d'/2$ initially active edges with vertices in $Q'$ is at most
$$
\mathbb{P}\left(\mathrm{Bin}\left(n\cdot 2^{d'},p\right)\geq d'/2\right)\leq{n\cdot 2^{d'}\choose d'/2}\cdot p^{d'/2}\leq\left(pn\cdot  2^{d'}\right)^{d'/2} 
<2^{-(4-c')c'n/2}
=o(2^{-1.1n}).
$$
The union bound over at most $2^n\cdot (3d)\cdot {n\choose 3d}$ choices of a subcube completes the proof.

\subsection{Proof of the upper bound in \cref{th:stars}}

For every $\ell\geq 2$, let $p^{(\ell)}=2^{-0.2\cdot n^{1/(\ell-1)!}}$. We prove by induction on $\ell\geq 2$ that 
\begin{equation}
 \mathbb{P}(\langle\mathbf{Q}\rangle_{K_{1,\ell}}=Q_n)=1-n^{-\omega(1)},\quad\mathbf{Q}\sim\mathcal{Q}_{n,p^{(\ell)}}.
\label{eq:upper-superpoly}
\end{equation} 

For the base case $\ell=2$, take $p=2^{- n}\ll p^{(1)}$, and let $\mathbf{Q}\sim\mathcal{Q}_{n,p}$. Then, the expected number of edges in $\mathbf{Q}$ is equal to $\Theta(n)$. Therefore, by the Chernoff bound, there are edges in $\mathbf{Q}$ with probability $1-n^{-\omega(1)}$ and therefore $\mathbb{P}(\langle\mathbf{Q}\rangle_{K_{1,2}}=Q_n)=1-n^{-\omega(1)}$, as required.

Now, assume $\ell\geq 3$ and that the induction hypothesis~\eqref{eq:upper-superpoly} holds for $K_{1,\ell-1}$-process. We proceed with two activation phases.

\noindent{\bf Phase 1: Activation of an $n^{1/(\ell-1)}$-subcube.} Let 
$$
p_1=2^{-0.21\cdot n^{1/(\ell-1)!}},\quad \mathbf{Q}_1\sim\mathcal{Q}_{n,p_1},\quad s=2^{(\ell-2)!}\cdot n^{1/(\ell-1)}.
$$

Fix $v\in V_n$. Let $Q'=Q'(v)$ be the subcube on the set of vertices $\{v\oplus x_1e_{1}\oplus\ldots\oplus x_se_{s},\,x_1,\ldots,x_s\in\{0,1\}\}$. The vertex $v$ is {\it rich} if for every vertex $u$ in $Q'$ at distance at most $\ell-2$ from $v$, the edges $\{u,u\oplus e_{s+1}\},\ldots,\{u,u\oplus e_{s+\ell-1}\}$ belong to $\mathbf{Q}_1$. Let $\mathcal{R}(v)$ be the event that $v$ is rich. 

 For any vertex $v$ there are at most $n^{2\ell}$ vertices $v'$ at distance at most $2\ell$ from $v$. Therefore, there are at most $n^{2\ell}$ vertices $v'$ such that $\mathcal{R}(v)$ and $\mathcal{R}(v')$ are dependent. 

Let $X$ be the number of rich vertices. We apply Janson's inequality~\eqref{eq:Janson} for $\mathbb{P}(X=0)$. We get 
\begin{align*}
\mu:=\mathbb{E}X & =\sum_v\mathbb{P}(\mathcal{R}(v))=2^n\cdot\mathbb{P}(\mathcal{R}(\mathbf{0}))=2^n p_1^{(\ell-1)\left(1+s+{s\choose 2}+\ldots+{s\choose\ell-2}\right)}\\
&=
2^{n-(0.21+o(1))\cdot n^{1/(\ell-1)!}\cdot n^{(\ell-2)/(\ell-1)}\cdot 2^{(\ell-2)(\ell-2)!}\cdot (\ell-1)/(\ell-2)!}\\
&\geq 
2^{n-(0.21+o(1))\cdot n^{1/(\ell-1)+(\ell-2)/(\ell-1)}\cdot 2\cdot 2}>2^{0.1\cdot n}
\end{align*}
and
$$
 \Delta\leq \mu\cdot n^{2\ell}<\mu^2\cdot n^{2\ell}\cdot 2^{-0.1\cdot n}.
$$
By Janson's inequality, $\mathbb{P}(X=0)=n^{-\omega(1)}.$

Fix $v$ such that $\mathcal{R}(v)$ holds and let $Q'=Q'(v)$ be the corresponding subcube. Clearly, every edge that contains a vertex from $Q'$ gets activated in the $K_{1,\ell}$-process. Indeed, every edge that contains a vertex of $Q'$ at distance at most $\ell-2$ from $v$ gets activated immediately. Next, by induction, every vertex $u\in V(Q')$ at distance $d\geq \ell-1$ from $v$ has $d\geq\ell-1$ neighbours in $Q'$ at distance $d-1$ from $v$. Thus, every edge incident with $u$ gets activated.

\noindent{\bf Phase 2: Inductive extension of subcubes.} Now, sample $\mathbf{Q}_2\sim\mathcal{Q}_{n,p_2}$ independently of $\mathbf{Q}_1$, where $p_2=p_1$. Note that $p_1+p_2\leq p^{(\ell)}$.
Set $Q^{(0)}:=Q'$. Proceed by induction.  For every $j\in[n-s]$, define $\hat Q^{(j-1)}:=Q^{(j-1)}\oplus e_{s+j}$, $Q^{(j)}=Q^{(j-1)}\cup\hat Q^{(j-1)}$, and assume that 
\begin{itemize}
\item all edges in $Q^{(j-1)}$ and between $Q^{(j-1)}$ and $\hat Q^{(j-1)}$ got activated,
\item  $\mathrm{dim}(Q^{(j-1)})\geq\mathrm{dim}(Q^{(0)})=s$.
\end{itemize}
Since edges between $Q^{(j-1)}$ and $\hat Q^{(j-1)}$ form a perfect matching, in order to activate all edges in $Q^{(j)}$, it suffices to activate all edges in $\hat Q^{(j-1)}$ in a $K_{1,\ell-1}$-process. By the induction hypothesis~\eqref{eq:upper-superpoly} for the $K_{1,\ell-1}$-process, since $p^{(\ell-1)}(s)=2^{-0.2\cdot s^{1/(\ell-2)!}}=2^{-0.4 n^{1/(\ell-1)!}}\ll p_2$,
$$
 \mathbb{P}\left(\langle\mathbf{Q}_2\cap \hat Q^{(j-1)}\rangle_{K_{1,\ell-1}}=\hat Q^{(j-1)}\right)=1-n^{-\omega(1)}.
$$
All edges of $Q_n$ incident to vertices of $\hat Q^{(j)}$ get activated as well since every vertex in $\hat Q^{(j)}$ has degree at least $s\gg\ell-1$.

The union bound over $n-s$ subcube-extension steps completes the proof.

\section*{Acknowledgements} The first author thanks his co-authors for the rare opportunity to be listed first on a paper with two co-authors. The last author admits that he has never come so close to not being the last author on a paper.

The authors thank Alberto Espuny Díaz for bringing the recent preprint~\cite{resolution} to their attention.

\section*{Ai disclosure}
After all proofs had been completed and the initial draft had been written, ChatGPT 6.3 Astra was used solely to improve the presentation of the paper, correct typographical errors, and check the correctness of the mathematical arguments. 

\bibliographystyle{plain}
\bibliography{main.bib}

\end{document}